\documentclass{article}
\usepackage[utf8]{inputenc}

\usepackage{amsmath, amssymb, amsthm}

\usepackage[all]{xy}
\usepackage{hyperref}
\usepackage{tikz}
\usetikzlibrary{decorations.pathreplacing, calligraphy, braids}
\usepackage{xcolor}
\usepackage{graphicx}
\usepackage{comment}
\usepackage{caption}
\usepackage{subcaption}
\usepackage[margin = 2cm]{geometry}
\usepackage{tabularx}
\usepackage{caption}
\usepackage{subcaption}
\usepackage{authblk}

\newcommand{\got}[1]{\mathfrak{#1}}
\newcommand{\smallO}[1]{o(#1)}

\newcommand{\g}{\mathfrak{g}}

\newcommand{\fun}[1]{\mathcal{C}^{\infty}({#1})}
\newcommand{\R}[1]{\mathbb{R}^{#1}}

\newtheorem{theorem}{Theorem}[section]
\newtheorem{remark}[theorem]{Remark}

\newtheorem{lemma}[theorem]{Lemma}

\theoremstyle{definition}

\title{Extending geometric integrators to control systems -- an example study}
\author[1]{Oscar Cosserat\footnote{The research of O.C. has been founded by 
CEX2023-001347-S grant from % funded by\\ 
MICIU/AEI/10.13039/501100011033.
}}
\author[2]{Damiano Rigo}
\author[3]{Vladimir Salnikov}

\affil[1]{ICMAT, C. Nicolás Cabrera, 13-15, Fuencarral-El Pardo, 28049 Madrid,
Spain, oscar.cosserat@icmat.es}

\affil[2]{School of Mathematics, Jilin University, 2699 Qianjin Street, Changchun City,  Jilin, 130012, China, damianorigo@jlu.edu.cn}

\affil[3]{LaSIE UMR 7356 CNRS / La Rochelle University, Avenue Michel Crépeau,  La Rochelle, 17042, France, vladimir.salnikov@univ-lr.fr} 
\date{\vspace*{-2em}}

\begin{document}

\maketitle

\begin{abstract}
In this paper, we study control systems in the context of geometric integrators. On a simple low dimensional example admitting an unstable trajectory, we observe that geometric numerical methods --- adapted for a free system --- also perform better than the classical ones after adding a control.

\end{abstract}

\section*{Introduction}

This paper continues a long series of works related to exploring internal geometric structure for dynamical equations coming from mechanics. The goal of this series is multiple. It includes in particular the design of numerical methods that preserve these structures to use them as a proxies for keeping track of physical properties of the systems --- such methods are called geometric integrators. It is well known since decades that symplectic integrators are appropriate for finite even dimensional Hamiltonian systems (\cite{verlet, yoshida, hairer2006}). Since then, there have been numerous works on various generalizations of those:
generalizing the Hamiltonian approach to Poisson setting (\cite{oscar, Oscar2022}), 
adding constraints (\cite{marsden1, marsden2, dirac1, LSH, dirac2023}), interactions (\cite{PHS1, PHS2}), even dissipation (\cite{isola-ber-car, OC-VS-dissip, colombo2026discrete, SaCSa}). Clearly, not all of them resulted in geometric integrators strictly speaking, or at least not yet --- more detailed reviews can be found in \cite{CHR, daria2021, RSHD}.

In this paper we make a brief comparison of different numerical methods for a small dimensional, yet interesting control system. 
Talking about geometric integrators in the context, in some sense here we go halfway: we take a dynamical system which, without control, admits a lot of internal structure (Lie groups, Poisson structure on the dual of a Lie algebra) and we spell-out numerical methods that respect this structure. 
Then, we add control to it in a straightforward way, not modifying the methods. Indeed, this control is not supposed to break the internal structure we expect, and therefore confirms ``experimentally'' that geometric discretizations behave better than standard methods.
    
As a test case, we study a natural model of a truck--trailer dynamics (\cite{rigo2024state, rigo2024geometric}) from different modelling perspectives. A particular feature is that while being relatively simple, this system admits a non-stable trajectory (backward steering) which is challenging to properly reproduce in numerical simulations -- we use different descriptions of this trajectory to compare the methods.
More precisely, one can either view the system as a two-body articulated mechanism with a constraint or introduce some angle parametrization to resolve this constraint. The latter approach produces further two alternatives: straightforward simulation, or group or algebra structure based methods. For each of these descriptions, we introduce the appropriate control and compare the precision of computation. Moreover, having in mind that the initial system without control admits analytic solutions, we use them to construct some piecewise constant control approximation of the studied trajectory, and compare it with the numerical results.

The paper is organized as follows.
In Section \ref{sec: Description of the truck-trailer dynamics} we describe the dynamical system under study.
In Section \ref{sec: Two families of geometric methods} we investigate its geometric structure and the geometric methods used for simulations.
Section \ref{sec: Numerical simulations} is devoted to numerical comparison of various integration methods.
Perspectives for future works are depicted in the last section.
The Appendix provides the details of dynamics computed out of the different numerical methods we compared.
%\newpage

\section{Description of the truck-trailer dynamics}\label{sec: Description of the truck-trailer dynamics}

\begin{figure}[htp]
\begin{center}
\includegraphics[trim={0 0 0 0}, clip, width=0.48\columnwidth]{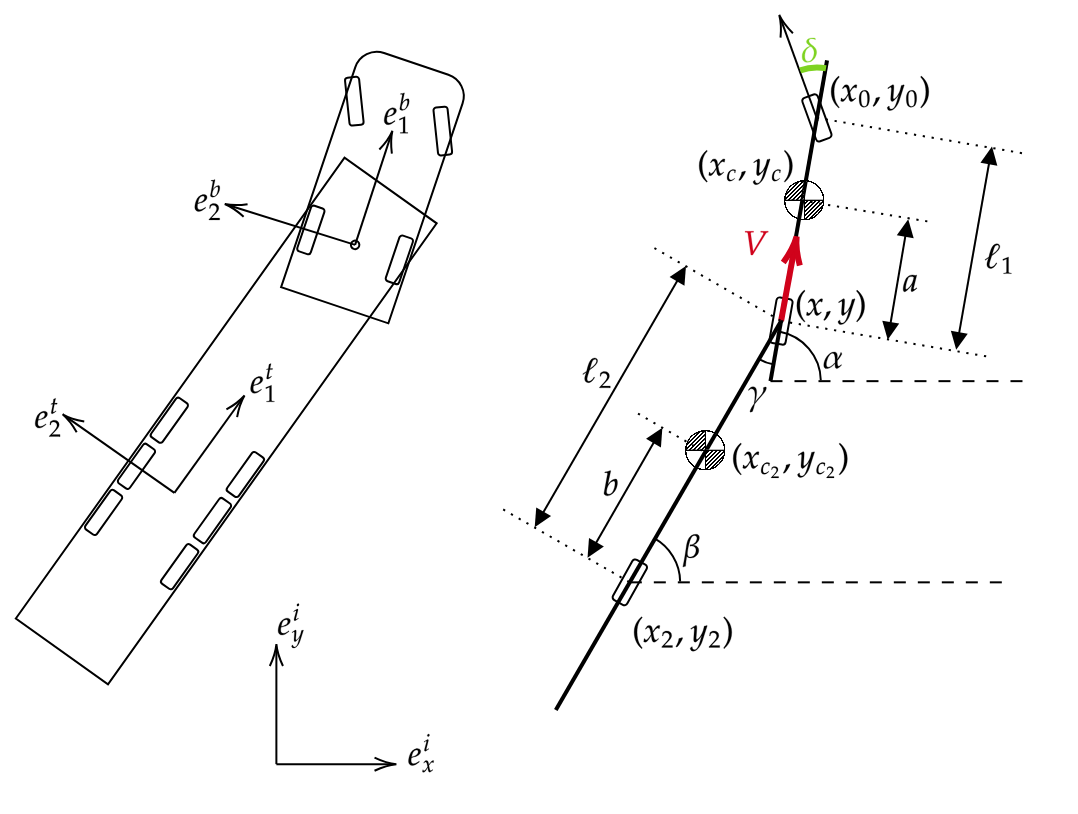}
    \caption{Scheme of truck trailer model.}
    \label{img: truck and trailer}
\end{center}
\end{figure}

The system under study is an articulated vehicle composed of a leading truck and a trailer (Figure \ref{img: truck and trailer}).
We consider an inertial frame of reference $\Sigma_i=\left\{ e^i_x,e^i_y \right\}$, a right-handed body frame $\Sigma_b=\left\{ e^b_1,e^b_2 \right\}$ on the truck, centered in the position of the midpoint of the rear axle $(x,y)$, and a right-handed body frame $\Sigma_t=\left\{ e^t_1,e^t_2 \right\}$ on the trailer, centered in the position of the midpoint of the rear axle $(x_2,y_2)$.

From the geometric perspective, the configuration space of the truck is isomorphic to $\mathrm{SE}(2)$ with a natural choice of coordinates $(x,y,\alpha)$ with respect to the inertial frame, where $\alpha$ is the angle that the truck forms with some fixed axis. 
At a fixed distance $\ell_1$ from $(x,y)$, the pair $(x_0,y_0)$ represents the midpoint of the front axle.
Also the configuration space of the trailer is given by $\mathrm{SE}(2)$ with coordinates $(x_2,y_2,\beta)$.
The pair $(x_2,y_2)$ represents the position of the midpoint of the rear axle and $\beta$ is the angle with respect to that same axis. 
The trailer is hooked to the truck through an articulation point set in $(x,y)$.
These points are related by
\begin{equation}\label{eq:l2}
        x_2 = x - \ell_2 \cos{\beta}, \quad
        y_2 = y - \ell_2 \sin{\beta},
\end{equation}
where $\ell_2$ is is the distance between $(x,y)$ and $(x_2,y_2)$.
The kinematics of the truck and the trailer is modelled as of rigid bodies with nonholonomic constraints corresponding to absence of transversal sliding, given by: 
\begin{align}
    \dot{x}\sin{\alpha}-\dot{y}\cos{\alpha} =0,\label{eq: nh constraint alpha}\\
    \dot{x}_2\sin{\beta}-\dot{y}_2\cos{\beta} =0.\label{eq: nh constraint beta}
\end{align}
From the non-holonomic constraint \eqref{eq: nh constraint alpha} one can obtain the evolution of $x$ and $y$ as
\begin{equation*}
    \dot{x} = V \cos{\alpha}, \quad \dot{y} = V \sin{\alpha},
\end{equation*}
where $V$ is the linear velocity aligned with the truck.
In the front wheels $(x_0, y_0)$ is applied a steering angle $\delta$ which allows the truck to turn around the pivot $(x,y)$ with angular velocity
\begin{equation}\label{eq: steering angle and angular velocity}
\dot{\alpha} = \omega = \frac{V}{\ell_1}  \tan{\delta}.
\end{equation}
A similar consideration provides the equations for the trailer
\begin{equation*}
%    \begin{split}
        \dot{x}_2 = V_2 \cos{\beta},\quad
        \dot{y}_2 = V_2 \sin{\beta},\quad
        \dot{\beta}_2 = \omega_2,
 %   \end{split}
\end{equation*}
where 
%\begin{equation*}
 $   V_2 = V \cos{(\alpha -\beta)}$ 
%\end{equation*}
is the linear velocity along the trailer, and
%\begin{equation*}
 $   \omega_2 = \frac{V}{\ell_2} \sin{(\alpha -\beta)},$
%\end{equation*}
is the angular velocity with pivot point $(x_2, y_2)$.
Considering these constraints, the kinematics of the combined systems can be written as
\begin{align}\label{eq:kinematics}
\begin{aligned}
    \dot{x} =& V \cos{\alpha}, & \dot{x}_2 =& V \cos{(\alpha-\beta)} \cos{\beta},\\
    \dot{y} =& V \sin{\alpha}, & \dot{y}_2 =& V \cos{(\alpha-\beta)} \sin{\beta},\\
    \dot{\alpha} =& \omega, & \dot{\beta} =& \frac{V}{\ell_2} \sin{(\alpha - \beta)}.\\
\end{aligned}
\end{align}
Another way to represent the orientation of the trailer consists in considering the angle $\gamma = \alpha - \beta$ with the truck. 
With this choice, the dynamics equations become
\begin{equation}\label{eq:kinematics gamma}
\begin{aligned}
    \dot{x} =& V \cos{\alpha}, & \dot{x}_2 =& V \cos{\gamma} \cos{(\alpha-\gamma)},\\
    \dot{y} =& V \sin{\alpha}, & \dot{y}_2 =& V \cos{\gamma} \sin{(\alpha-\gamma)},\\
    \dot{\alpha} =& \omega, & \dot{\gamma} =& \omega - \frac{V}{\ell_2} \sin{\gamma}.\\
\end{aligned}
\end{equation}
For dynamics and control purposes, we will work with the angle $\gamma$ instead of the angle $\beta$.

In the sequel we will consider these equations as a control system for obvious control variables: $V$ -- the linear velocity of the truck and $\delta$ -- the steering angle. The latter one will be implicitly present in $\omega$, as highlighted in \eqref{eq: steering angle and angular velocity}, making thus \eqref{eq:kinematics} and \eqref{eq:kinematics gamma} complete.

To compute the Lagrangian of the system, we consider the truck and the trailer as two separate rigid bodies with their centers of mass positioned at a certain distance from the wheel contact points, and with no potential (see Figure \ref{img: truck and trailer}).
This model is represented by the classical Chaplygin sleigh (see e.g., \cite{bloch2004nonholonomic}, \cite{rigo2023second}).
The mass of the truck is $m_1$. The truck is set at distance $a$ from the rear wheels $(x,y)$ along its main direction in the position $(x_c,y_c)$ where
\begin{equation}\label{eq: com truck}
    x_c = x + a \cos{\alpha},\quad y_c = y + a \sin{\alpha}.
\end{equation}
The moment of inertia of the truck is given by $J_1$.
The mass of the trailer is $m_2$. The trailer is set at distance $b$ from the rear wheels $(x_2,y_2)$ along its main direction, in the position $(x_{c_2},y_{c_2})$ where
\begin{equation}\label{eq: com trailer}
    x_{c_2} = x_2 + b \cos{\beta} = x + (b-\ell_2) \cos{\beta}, \quad
    y_{c_2} = y_2 + b \sin{\beta} = y + (b-\ell_2) \sin{\beta}.
\end{equation}
The moment of inertia of the trailer is given by $J_2$.
The kinetic energies for the truck and trailer are given by
\[
    L_1 = \frac{1}{2} m_1 (\dot{x}_c^2 + \dot{y}_c^2) + \frac{1}{2} J_1 \dot{\alpha}^2,\quad
    L_2 = \frac{1}{2} m_2 (\dot{x}_{c_2}^2 + \dot{y}_{c_2}^2) + \frac{1}{2} J_2 \dot{\beta}^2,
\]
respectively.
The Lagrangian of the system is obtained by summing the contribution of the two kinetic energies $L = L_1 + L_2$.
From equations \eqref{eq: com truck}-\eqref{eq: com trailer} and from the nonholonomic constraints \eqref{eq: nh constraint alpha}-\eqref{eq: nh constraint beta} a simple computation provides
\[
\begin{split}
L 
=& \frac{1}{2} (m_1 + m_2) (\dot{x}^2 + \dot{y}^2) + \frac{1}{2} (J_1 + m_1 a^2) \dot{\alpha}^2 + \frac{1}{2} \big[ J_2 + m_2 (b^2 - \ell_2^2) \big] \dot{\beta}^2\\
=& \frac{1}{2} (m_1 + m_2) V^2 + \frac{1}{2} (J_1 + m_1 a^2) \omega^2 + \frac{1}{2}\big[ J_2 + m_2 (b^2 - \ell_2^2) \big] \frac{V^2}{\ell_2^2} \sin^2{(\alpha - \beta)}.
\end{split}
\]
Considering the angle $\gamma$ between the truck and trailer, the Lagrangian becomes
\begin{align}
\nonumber
    L(x, y, \alpha, \gamma, \dot x, \dot y, \dot \alpha, \dot \gamma) \equiv L(\dot x, \dot y, \dot \alpha, \dot \gamma) = 
    &     
    \frac{1}{2} (m_1 + m_2) (\dot{x}^2 + \dot{y}^2) 
    + \frac{1}{2} \big[ J_1 + J_2 + m_1 a^2 + m_2 (b^2 - \ell^2) \big] \dot{\alpha}^2 \\
     & \label{eq:lagrangian}
    - \big[ J_2 + m_2 (b^2 - \ell_2^2) \big] \dot{\alpha} \dot{\gamma}
    + \frac{1}{2} \big[ J_2 + m_2 (b^2 - \ell_2^2) \big] \dot{\gamma}^2\\
    =
    &
    \frac{1}{2} (m_1 + m_2) V^2 + \frac{1}{2} (J_1 + m_1 a^2) \omega^2 + \frac{1}{2} \big[ J_2 + m_2 (b^2 - \ell_2^2) \big] \frac{V^2}{\ell_2^2} \sin^2{\gamma}.
\nonumber
\end{align}

\newpage

\section{Two families of geometric methods}\label{sec: Two families of geometric methods}

In this section we address the geometric description of the equations governing the dynamics of the studied system from two perspectives: as kinematics on a Lie group and as dynamics on the dual to its Lie algebra (or on the dual to its tangent bundle) admitting a canonical Poisson structure. For both of them we explicitly construct appropriate discretizations. 

\subsection{Algebraic structure}

As mentioned above, the two rigid bodies under consideration, the truck and the trailer, both have a configuration space described by $\mathrm{SE}(2)$. The combined configuration space is thus given by $G_{ext} = \mathrm{SE}(2) \times \mathrm{SE}(2)$.
This space can be further simplified by taking into account the non-holonomic and hooking constraints to which the system is subjected.
Indeed, \eqref{eq:l2} provides us a direct computation for $(x_2,y_2)$ depending on the truck position and trailer orientation, allowing us to forget the dynamic equations of $x_2$ and $y_2$.
The new configuration space is thus $(x,y,\alpha,\gamma)$, which leads to redefining the combined configuration space as $G = \mathrm{SE}(2) \times \mathrm{SO}(2)$ (\cite{rigo2024state}).
The subscript ``ext'' in $G_{ext}$ stands for extension of the actual configuration space corresponding to ignoring the constraint.  
A generic element $g\in G$ admits the matrix representation
\begin{equation}\label{eq: SE(2)xSO(2) group}
g=
\begin{bmatrix}
    \cos{\alpha} & -\sin{\alpha} & x & 0 & 0 \\
    \sin{\alpha} & \cos{\alpha} & y & 0 & 0 \\ 
    0 & 0 & 1 & 0 & 0 \\ 
    0 & 0 & 0 & \cos{\gamma} & -\sin{\gamma} \\ 
    0 & 0 & 0 & \sin{\gamma} & \cos{\gamma} \\ 
\end{bmatrix} \in G.
\end{equation}
Given the Lie algebra $\mathfrak{g}=\mathfrak{se}(2)\times \mathfrak{so}(2)$ with generic element given by
\begin{equation}\label{eq: se(2)xso(2) algebra}
    \eta
    =
    \begin{bmatrix}
    0 & -\eta^{\alpha} & \eta^x & 0 & 0\\
    \eta^{\alpha} & 0 & \eta^y & 0 & 0\\ 
    0 & 0 & 0 & 0 & 0\\ 
    0 & 0 & 0 & 0 & -\eta^{\gamma}\\ 
    0 & 0 & 0 & \eta^{\gamma} & 0 \\ 
\end{bmatrix}
\end{equation}
we introduce the Lie algebra isomorphism ${}^\wedge : \mathbb{R}^4 \rightarrow \mathfrak{se}(2)\times \mathfrak{so}(2)$
\begin{equation*}
\begin{bmatrix}
    \eta^x \\
    \eta^y \\
    \eta^{\alpha} \\
    \eta^{\gamma} \\
\end{bmatrix}^{\wedge}
\cong
\begin{bmatrix}
    0 & -\eta^{\alpha} & \eta^x & 0 & 0\\
    \eta^{\alpha} & 0 & \eta^y & 0 & 0\\ 
    0 & 0 & 0 & 0 & 0\\ 
    0 & 0 & 0 & 0 & -\eta^{\gamma}\\ 
    0 & 0 & 0 & \eta^{\gamma} & 0 \\ 
\end{bmatrix},
\end{equation*}
from the Lie algebra $(\mathbb{R}^4,\star)$ to the matrix Lie algebra $(\mathfrak{g} ,[\cdot,\cdot])$, where $\star:\mathbb{R}^4\times\mathbb{R}^4\rightarrow\mathbb{R}^4$ is the Lie bracket operation on $\mathbb{R}^4$ defined as
\begin{equation*}
    \begin{bmatrix}
    \eta^x_1 \\
    \eta^y_1 \\
    \eta^{\alpha}_1 \\
    \eta^{\gamma}_1 \\
\end{bmatrix}
\star
    \begin{bmatrix}
    \eta^x_2 \\
    \eta^y_2 \\
    \eta^{\alpha}_2 \\
    \eta^{\gamma}_2 \\
\end{bmatrix}
=
    \begin{bmatrix}
    -\eta^\alpha_1\eta^y_2+\eta^\alpha_2\eta^y_1 \\
    \eta^\alpha_1\eta^x_2-\eta^\alpha_2\eta^x_1 \\
    0 \\
    0 \\
\end{bmatrix},
\end{equation*}
and $[\cdot,\cdot]$ is the usual matrix commutator on $\mathfrak{g}$.

Having highlighted the group structure that is the configuration space of the dynamics, it is possible to trivialize the tangent bundle as
\[
T G \simeq G \times \mathfrak{g}
\]
where the velocities are represented in the Lie algebra $\mathfrak{g}$ via left translation.
The left-trivialized dynamics 
of \eqref{eq:kinematics}, obtained from $\lambda^{\wedge} =g_{ext}^{-1}\dot{g}_{ext}$, is given by $\lambda = (\lambda_x, \lambda_y, \lambda_{\alpha}, \lambda_{\gamma})$ where
\begin{equation*}\label{eq: left-trivialised velocities}
        \lambda_x = V, \quad
        \lambda_y = 0, \quad
        \lambda_{\alpha} = \omega, \quad
        \lambda_{\beta} = \omega - \frac{V}{\ell_2} \sin{\gamma}. 
\end{equation*}
The final reduced system on the group $G$ is
\begin{equation} \label{eq:g-kinematics}
 \dot g = g \lambda^{\wedge}
\end{equation}
where $g$ admits the matrix representation as in \eqref{eq: SE(2)xSO(2) group}, and $\lambda^{\wedge}$ admits the matrix representation
\begin{equation*}
\lambda^{\wedge}
=
\begin{bmatrix}
    0 & -\omega & V & 0 & 0\\
    \omega & 0 & 0 & 0 & 0\\ 
    0 & 0 & 0 & 0 & 0\\ 
    0 & 0 & 0 & 0 & -\omega + \frac{V}{\ell_2} \sin{\gamma}\\ 
    0 & 0 & 0 & \omega - \frac{V}{\ell_2} \sin{\gamma} & 0 \\ 
\end{bmatrix}
\end{equation*}
as in \eqref{eq: se(2)xso(2) algebra}.

\subsection{Geometric methods on Lie groups}\label{sec:Lie_methods}

\subsubsection*{Explicit geometric Euler}

The geometric form of the explicit Euler method takes into consideration the dynamics on Lie group provided in equation \eqref{eq:g-kinematics}.
It's main idea is to preserve the Lie group structure, making use of the fact that the exponential map takes values in $G$. The generic form of the integrator is
\begin{equation}\label{eq:geo_Euler}
g_{k+1} = g_k \exp( h \lambda_k).
\end{equation}

\subsubsection*{Geometric Runge-Kutta, RKMK4}

The geometric form of the Runge-Kutta method (also called Runge–Kutta–Munthe–Kaas method) constructs a scheme that preserves the underlying group structure of the system by exploiting the dynamics on the Lie group and its associated Lie algebra, thus ensuring that the numerical solution remains on the group throughout the integration.
In this work we will focus on Runge–Kutta–Munthe–Kaas method of order 4.
For a more detailed explanation, see \cite{munthe1995lie}, \cite{munthe1998runge}, \cite{munthe1999high}.
The main idea behind the method is to compute the velocity on the Lie algebra $\mathfrak{g}$ instead of on the tangent bundle $TG$.
Given the exponential map $\exp: \mathfrak{g} \rightarrow G$,
we can identify the tangent space $T_{\xi}\mathfrak{g}$ with the Lie algebra $T_{\xi}\mathfrak{g} \simeq \mathfrak{g}$, and consider its differential map $d \exp_{\xi} : \mathfrak{g} \rightarrow T_{\exp \xi} G $ that takes the form
\[
d\exp_\xi (\eta) = T_e L_{\exp(\xi)}
\left(\frac{1-\exp({-\mathrm{ad}_\xi})}{\mathrm{ad}_\xi} \eta \right).
\]
Once the velocity on the tangent space $T_gG$ are computed, we trivialize it back to the Lie algebra through the inverse map
\begin{equation*}\label{eq: exp_inv}
\mathrm{d} \exp^{-1}_{\xi} = \frac{\mathrm{ad}_\xi}{1-\exp({-\mathrm{ad}_\xi})} = \sum_{k=0}^{\infty} \frac{(-1)^kB_k}{k!} \mathrm{ad}_{\xi}^{k}.
\end{equation*}
Here $B_k$ is the $k$-th Bernoulli number
\[
B_k= 
\begin{cases}
0 & \text{if $k$ odd and $k \ne 1$} \\
1, -\frac{1}{2}, \frac{1}{6}, -\frac{1}{30}, \frac{1}{42}, ... & \text{if $k = 0,1,2,4,6...$}
\end{cases}
\]
For practical numerical computations, this infinite series is truncated at second order in ad $F: \mathfrak{g} \times \mathfrak{g} \rightarrow \mathfrak{g}$
\[
F(K,\lambda) = \lambda + \frac{1}{2} \, \mathrm{ad}_K \, \lambda +\frac{1}{12} \, \mathrm{ad}_K^2 \, \lambda.
\]
The RKMK4 method is constructed based on the classical fourth-order Runge-Kutta scheme, described by the Butcher tableau
\[
\begin{array}{c|cccc}
0   & 0   &     &     &     \\
1/2 & 1/2 &     &     &     \\
1/2 & 0 & 1/2 &     &     \\
1   & 0 & 0 & 1 &     \\
\hline
    & 1/6 & 2/6 & 2/6 & 1/6
\end{array}
\]
The RKMK4 thus produces the following scheme
\begin{align*}
    \lambda_1 =& \lambda\left(g_k, t_k\right),
    &
    K_1 =& F(0, \lambda_1),
    \\
    \lambda_2 =& \lambda\left( g_k \exp\left(\frac{h}{2} K_1\right), t_k + \frac{h}{2} \right),
    &
    K_2 =& F\left(\frac{h}{2} K_1, \lambda_2 \right),
    \\
    \lambda_3 =& \lambda\left( g_k \exp\left(\frac{h}{2} K_2\right), t_k + \frac{h}{2} \right),
    &
    K_3 =& F\left(\frac{h}{2} K_2, \lambda_3 \right),
    \\
    \lambda_4 =& \lambda\left( g_k \exp\left(h K_3\right), t_k + h \right),
    &
    K_4 =& F\left(h K_3, \lambda_4 \right). \\
\end{align*}
The group-valued numerical solution at the \((k+1)\)-th step is finally given by
\[
g_{k+1} = g_k \exp \left( \frac{h}{6} \left( K_1 + 2K_2 + 2K_3 + K_4 \right) \right).
\]

\begin{remark}\label{rmk: geom to std RK}
For a dynamics evolving on an abelian Lie group, the geometric 4th order Runge-Kutta coincides with the standard 4th order Runge-Kutta.
A similar result can be applied to Runge-Kutta methods of different orders.
\end{remark}

\subsection{Birealisation and Hamiltonian Poisson integrators for $se^*(2)$}\label{sec:bireal}

Hamiltonian dynamics and Poisson structures provide the theoretical framework for classical mechanics on phase space. Their strength lies in the invariant theory that underlies dynamics. In particular, Hamiltonian dynamics efficiently deals with Lie groups of symmetries, making it well suited for our setting of interest.
A wide variety of numerical methods have been designed so that numerical iterates inherit these invariants. A general framework for the construction of structure-preserving integrators in Poisson geometry was introduced in \cite{oscar} and implemented in \cite{Oscar2022}. The resulting methods are called ``Hamiltonian Poisson integrator'' because they admit a modified Hamiltonian. This allows backward error analysis, yielding a stability theory for such Poisson integrators \cite{cosserat2025}.

Hamiltonian Poisson integrators on $so^*(d)$, $d \geq 2$, have been constructed in \cite[Ex. 3]{Oscar2022} using the Cayley map. In this section, we adapt this result in order to obtain Hamiltonian Poisson integrators on the semi-direct product $se^*(d)$.

\begin{remark}\label{rk:abelian}
Since $SO(2)$ is abelian, the Poisson structure on the dual of its Lie algebra $so^*(2)$ is trivial. Therefore, on $se^*(2) \simeq so^*(2) \times \R{2}$, the non-trivial Hamiltonian dynamics happens on $\R{2}$. The $so^*(2)$ factor is a space of constant parameters.
The computations of the present sections also hold in the more intricate context of $se^*(d)$ for $n \geq 3$. Both dynamics and numerics are expected to be richer in this higher dimensional context, due to the fact that $SO(d)$ is no longer abelian. 
\end{remark}

We set $G = SE(2)$ and $\g = se(2)$ its Lie algebra. For the sake of those computations, we consider those as subspaces of the space of $3 \times 3$ real matrices. Therefore, 
$$G = \left\{
\begin{pmatrix}
    R & x\\ 0 & 1
\end{pmatrix}\in \mathcal{M}_{2}(\R{}), R \in SO(2), x \in \R{2} \right\}$$
and
$$\g = \left\{
\begin{pmatrix}
    A & x\\ 0 & 0
\end{pmatrix} \in \mathcal{M}_{2}(\R{}), A \in so(2), x \in \R{2} \right\}.$$
Let us define the Cayley isomorphism
\begin{equation}
   \psi \colon \begin{array}{ccc}
    G & \to & \g\\
                \begin{pmatrix} 
                R & x\\
                0 & 1
                \end{pmatrix}
                & \mapsto & 
                \begin{pmatrix}
                    2(R-I)(R+I)^{-1} & x\\
                    0 & 0
                \end{pmatrix}
    \end{array}.
\end{equation}
The computation of a birealisation for $se^*(2)$ equipped with its canonical Poisson structure relies on the computation of cotangent lifts of $\psi$ and its inverse.

\begin{remark}
For the sake of those computations, all the bundles are trivialised. Tangent and cotangent bundles of the vector spaces $\g$ and $\g^*$ are naturally trivial. The tangent and cotangent bundles of a Lie group $G$ are left trivialised:
\begin{equation}\label{eq:trivialised}
\begin{array}{ccc}
T G & \to & G \times \g\\
\delta R & \mapsto & R^{-1} \delta R
\end{array}
\text{\qquad and \qquad} 
\begin{array}{ccc}
T^* G & \to & G \times \g^*\\
\Pi_R & \mapsto & R^{-1} \Pi_R
\end{array}.
\end{equation}
The base of a trivialised bundle will always be written as the first factor, as in $TG \simeq G \times \g$ (see, e.g., \cite{rigo2021comparison}, \cite{rigo2022second}).
\end{remark}

\begin{lemma}\label{lem:exp}
Let $\begin{pmatrix}
    A & x\\ 0 & 0
\end{pmatrix} \in \g$. Then,
$\exp{\begin{pmatrix}
    A & x\\ 0 & 0
\end{pmatrix}} = 
\begin{pmatrix}
e^A & \sum\limits_{n \geq 1} \frac{A^{n-1}}{n!}\cdot x\\
0 & 1
\end{pmatrix}$.
\end{lemma}

\begin{proof}
By definition of the exponential, $\exp{\begin{pmatrix}
    A & x\\ 0 & 0
\end{pmatrix}} = \begin{pmatrix}
    Id & 0 \\ 0 & 1
\end{pmatrix} + \sum\limits_{n \geq 1} \frac{1}{n!}\begin{pmatrix}
    A & x\\ 0 & 0
\end{pmatrix}^n$. Now, a recurrence proves
\begin{equation}
    \forall n \geq 1, \; \begin{pmatrix}
    A & x\\ 0 & 0
\end{pmatrix}^n = \begin{pmatrix}
    A^n & A^{n-1} \cdot x\\ 0 & 0
\end{pmatrix},
\end{equation}
which concludes the lemma.
\end{proof}
Now, let us compute the differential of $\psi.$

\begin{lemma}\label{lem:tangent_psi}
Let $g = \begin{pmatrix} 
                R & x\\
                0 & 1
                \end{pmatrix} \in G$.
The tangent map of $\psi$ at $g$ is
\begin{equation}\label{eq:T_Rpsih}
    \begin{array}{cccl}
T_g \psi \colon & T_g G & \to & \g \\
                & \begin{pmatrix}
                    \Tilde{A} & \tilde{y}\\
                    0 & 0 
                \end{pmatrix} & \mapsto & \begin{pmatrix}
                    4(I+R)^{-1} \Tilde{A} (I+R)^{-1} & \tilde{y}\\
                    0 & 0
                \end{pmatrix}
    \end{array}.
\end{equation}
Furthermore, after trivializing the tangent bundle $TG = G \times \g$ through left translations, the tangent map of $\psi$ at $g \in G$ is
\begin{equation}\label{eq:T_RpsiH}
    \begin{array}{cccl}
T_g \psi \colon & \g & \to & \g \\
                & \begin{pmatrix}
                    A & y\\ 0 & 0
                \end{pmatrix} & \mapsto & \begin{pmatrix}
                    4(I+R^{-1})^{-1} A (I+R)^{-1} & R y\\
                    0 & 0
                \end{pmatrix}
    \end{array}.
\end{equation}
\end{lemma}

\begin{remark}\label{rk:translate}
    In the equations \eqref{eq:T_Rpsih} and \eqref{eq:T_RpsiH}, $\begin{pmatrix}
                    A & y\\ 0 & 0
                \end{pmatrix} = g^{-1} \begin{pmatrix}
                    \Tilde{A} & \tilde{y}\\
                    0 & 0 
                \end{pmatrix}  $.
\end{remark}

\begin{proof}
Let $A \in so(2).$ We compute
\begin{align}
    (Re^A + I)^{-1} &= (I + R + RA+ \smallO{A})^{-1}\\
                    &= (I + (I+R)^{-1}RA + \smallO{A})^{-1}(I+R)^{-1}\\
                    &= (I+R)^{-1} - (I+R)^{-1}RA(I+R)^{-1} + \smallO{A}
\end{align}
and therefore
\begin{align}
    (R e^A-I)(R e^A+I)^{-1} =&
    ( R + RA -I)( (I+R)^{-1} - (I+ R)^{-1} RA (I+R)^{-1}) + \smallO{A}\\
%                = (R-I)(R+I)^{-1} +  RA (I+R)^{-1} -  (-I+R)(I+R)^{-1} RA (I+R)^{-1} + \smallO{A}&\\
                =& (R-I)(R+I)^{-1} +  (I - (-I + R)(I+R)^{-1})RA(I+R)^{-1} + \smallO{A}\\
                =& (R-I)(R+I)^{-1} + 2(I+R)^{-1} RA (I + R)^{-1} + \smallO{A}.
\end{align}
This proves the upper left corner of Equation \eqref{eq:T_Rpsih}. The upper left corner of Equation \eqref{eq:T_RpsiH} comes then from $(I+R)^{-1} R = (R^{-1} + I)^{-1}.$ 

In order to compute the upper right corners of Equations \eqref{eq:T_Rpsih} and \eqref{eq:T_RpsiH}, let us denote by $\psi_{1 \, 2} \colon G \to \R{2}$ the upper right corner of the map $\psi$. From the lemma \ref{lem:exp} follows:
\begin{align*}
    \psi_{12}(g \exp{\begin{pmatrix}
                    A & y\\ 0 & 0
                \end{pmatrix}}) - \psi_{12}(g) &= R\sum\limits_{n \geq 1} \frac{A^{n-1}}{n!} \cdot y + x - x + o(\begin{pmatrix}
                    A & y\\ 0 & 0
                \end{pmatrix})\\
                &=Ry + o(\begin{pmatrix}
                    A & y\\ 0 & 0
                \end{pmatrix})
\end{align*}
and the proof concludes by noticing that in the remark \ref{rk:translate}, $\tilde{y} = Ry$.
\end{proof}

Let
\begin{equation}\label{eq:diffeo}
\begin{array}{cccl}
    \chi \colon    & \g & \to & G \\
    & \begin{pmatrix} A & x\\ 0 & 0 \end{pmatrix} &  \mapsto & \begin{pmatrix}( I+  \frac{A}{2})( I- \frac{A}{2})^{-1} & x\\ 0 & 1 \end{pmatrix}
\end{array}
\end{equation}
be the local inverse of the map $\psi$ around the identity of $G$.

\begin{remark}
In the equation \eqref{eq:diffeo}, $\chi$ is actually defined from $(\g,0)$ to $(G, Id)$, denoting neighborhoods of $0$ in $\g$ and $Id$ in $G$ respectively. In the sequel, we write $\g$ and $G$ instead of their respective neighborhoods. In particular, the reader may keep in mind that in the sequel, any element of the Lie algebra $\g$ has to be taken small enough. In terms of numerical methods, this will mean that the time-step will have to be chosen small enough.
\end{remark}

We compute now the cotangent lift of $\psi.$ Lemma \ref{lem:tangent_psi} provides the tangent lift $T \psi \colon T G \to T \g = \g \times \g.$ Therefore, for any $g \in G,$ the transpose of $T_g \psi$ yields a map
\begin{equation}
    (T_g \psi)^T \colon \g^* \to T^*_g G. 
\end{equation}
Evaluating this at $g = \phi(\omega)$, $\omega \in \g,$ this provides the cotangent lift
\begin{equation}
    T^* \psi \colon T^* \g \to T^* G
\end{equation}
of $\psi.$ 

\begin{remark}
By introducing the scalar product 
\begin{equation}\label{eq:<>}
<\begin{pmatrix}
    A & x\\
    0 & 0
\end{pmatrix},
\begin{pmatrix}
B & y\\
0 & 0
\end{pmatrix}> = \frac{1}{2}Tr(A^T B)+ x \cdot y
\end{equation}
on $\g,$ we use Riesz theorem to identify $\g \simeq \g^*.$ Therefore, $\g^*$ is also considered in the sequel as the space of matrices of the form 
$\begin{pmatrix}
A & x\\
0 & 0
\end{pmatrix}$, $A \in so(2)$, $x \in \mathbb{R}^2$. Note that thanks to the $\frac{1}{2}$ factor in front of the trace in the equation \eqref{eq:<>}, the map $\tau \in \R{} \mapsto \begin{pmatrix}
0 & \tau\\
- \tau & 0
\end{pmatrix} \in so(2)$ is an isometry: $\frac{1}{2}\text{Tr}\left(\begin{pmatrix} 0 & \tau\\-\tau & 0 \end{pmatrix} \cdot \begin{pmatrix} 0 & \tau\\-\tau & 0 \end{pmatrix}^T \right) = \tau^2$.

Tangent and cotangent vectors have proper mechanical meanings. Therefore, we still keep track of tangent and cotangent spaces and keep the notations $\g$ and $\g^*$, respectively for the Lie algebra and its dual.
\end{remark}

\begin{lemma}\label{lem:cotan}
The cotangent lift $T^* \psi$ of $\psi$ is the map given by
\begin{equation}\label{eq:T*psi}
    \begin{array}{ccccc}
           \g \times \g^* & \to & G &\times& \g^* \\
        
      \begin{pmatrix}
      A & x\\
      0 & 0
      \end{pmatrix},
      \begin{pmatrix}
      B & y\\
      0 & 0
      \end{pmatrix} 
      & \mapsto & \chi \begin{pmatrix}
      A & x\\
      0 & 0
      \end{pmatrix},&& \begin{pmatrix}
      (I - \frac{A}{2}) B (I + \frac{A}{2}) & (I-\frac{A}{2})(I+\frac{A}{2})^{-1} y\\
      0 & 0
      \end{pmatrix} 
    \end{array}.
\end{equation}
\end{lemma}

\begin{proof}
Let $A \in so(2)$ and set $R = (I+\frac{A}{2})(I-\frac{A}{2})^{-1} \in G.$ Then, $(I+R)^{-1} = \frac{2I - A}{4},$ $(I + R^{-1})^{-1} = \frac{2I + A}{4}$ and for any $B \in so(2),$
\begin{equation}\label{eq:substitution}
    4(I+ R^{-1})^{-1} B (I + R)^{-1} = (I + \frac{A}{2}) B(I- \frac{A}{2}).
\end{equation}
Setting $\omega = \begin{pmatrix} A & x\\ 0 & 0 \end{pmatrix} \in \got{g}$, the lemma \ref{lem:tangent_psi} and Equation \eqref{eq:substitution} provide
\begin{equation}\label{eq:Tchi}
   T_{\chi(\omega) } \psi \colon \begin{array}{ccc}
       \g & \to & \g  \\
       \begin{pmatrix} B & y\\ 0 & 0 \end{pmatrix} & \mapsto  & \begin{pmatrix}
(I + \frac{A}{2})B(I- \frac{A}{2}) & (I+\frac{A}{2})(I-\frac{A}{2})^{-1} y\\
0 & 0
\end{pmatrix}
   \end{array}.
\end{equation}
Now, we compute the transpose of the linear map of the equation \eqref{eq:Tchi} using the scalar product \eqref{eq:<>}. Let $\begin{pmatrix} C & z\\ 0 & 0 \end{pmatrix} \in \g^*$ be a test vector. Using $A^T = -A$ and the commutativity of matrices inside the trace,
\begin{align*}
    <(I + \frac{A}{2})B(I- \frac{A}{2}), C > &= < B, (I - \frac{A}{2})B(I + \frac{A}{2}) >\\
    <(I+\frac{A}{2})(I-\frac{A}{2})^{-1} y, z> &= < y, (I-\frac{A}{2})(I+\frac{A}{2})^{-1} z>
\end{align*}
and this yields   Equation \eqref{eq:T*psi}.
\end{proof}

Those computations provide a birealisation on $se^*(2)$. Indeed, by setting
\begin{align}
    \alpha \colon& \begin{array}{ccc}
        \g^* \times \g & \to & \g^* \\
        \begin{pmatrix} A & x\\ 0 & 0 \end{pmatrix}, \begin{pmatrix}B & y\\ 0 & 0\end{pmatrix} & \mapsto & \begin{pmatrix} (I - \frac{B}{2}) A (I + \frac{B}{2}) & (I-\frac{B}{2})(I+\frac{B}{2})^{-1} x \\ 0 & 0 \end{pmatrix}
    \end{array}\\
    \beta \colon & \begin{array}{ccc}
        \g^* \times \g & \to & \g^* \\
        \begin{pmatrix} A & x\\ 0 & 0 \end{pmatrix}, \begin{pmatrix}B & y\\ 0 & 0\end{pmatrix} & \mapsto & \begin{pmatrix} (I + \frac{B}{2}) A (I - \frac{B}{2}) & (I+\frac{B}{2})(I-\frac{B}{2})^{-1}x\\ 0 & 0 \end{pmatrix}
    \end{array},
\end{align}
the maps $(\alpha, \beta)$ provide a birealisation for the canonical Poisson structure on $\g^*$. Out of it, one can construct a Poisson integrator of order $1$ for any Hamiltonian $H \in \fun{\g^*}$. The numerical scheme is as followed, computing $P_{n+1} = \begin{pmatrix} A_{n+1} & x_{n+1}\\ 0 & 0 \end{pmatrix} \in \g^*$ out of $P_{n} = \begin{pmatrix} A_{n} & x_{n}\\ 0 & 0 \end{pmatrix} \in \g^*$:
\begin{align}\label{eq:barx}
    \alpha(\bar P_n, \Delta t \cdot \nabla_{\bar P_n}H) &= P_n \\
    \beta(\bar P_n, \Delta t \cdot \nabla_{\bar P_n}H) &= P_{n+1}
    \label{eq:barx2}
\end{align}
where $\bar P_n$ is an intermediate point implicitly defined by Equation \eqref{eq:barx}. Following Remark \ref{rk:abelian}, the $so^*(2)$ part remains constant: $A_{n+1} = A_n$, and the only relevant dynamical quantity is the sequence of iterates $(x_n)_n$. 

The discrete trajectory of this numerical method follows the flow a Hamiltonian close to $H$. In particular, it preserves the coadjoint orbits of $\g^*$ and is expected to verify some near-conservation of energy on long run simulations.

\begin{remark}
The method \eqref{eq:barx}-\eqref{eq:barx2} is of order $1$. The computations of the present section also provide higher order Hamiltonian Poisson integrators. To increase the order of the method, $\Delta t \cdot \nabla H$ has to be corrected by higher terms: $\Delta t \cdot \nabla H + (\Delta t)^2 \ldots$ For more details, see \cite{Busnot2025}.
\end{remark}

\subsection{Resulting dynamics on the Lie group $SE(2) \times SO(2)$ and Hamiltonian Poisson integrators for truck-trailers}

Let $L \colon se(2) \times so(2) \to \mathbb{R} $ the Lagrangian of Eq. \eqref{eq:lagrangian}. The Legendre transform provides a correspondence between velocities and momenta along a solution of the Euler--Lagrange equation:
\begin{align}\label{eq:p_x}
    p_x &= \frac{\partial L}{\partial \dot x} = (m_1 + m_2) \dot x\\ 
    p_y &= \frac{\partial L}{\partial \dot y} = (m_1 + m_2) \dot y\\ 
    p_\alpha &= \frac{\partial L}{\partial \dot \alpha} = (J_2 + m_2(b^2 - l_2^2))(\dot \alpha - \dot \gamma) + (J_1 + m_1 a^2) \dot \alpha\\ 
    p_\gamma &= \frac{\partial L}{\partial \dot \gamma} = (J_2 + m_2(b^2 - l_2^2))(\dot \gamma - \dot \alpha).
    \label{eq:p_gamma}
\end{align}
Let $H \colon    se^*(2) \times so^*(2) \to \R{}$ be the corresponding Hamiltonian through the Legendre transform:
\[
H(p_x, p_y, p_\alpha, p_\gamma) = \frac{p_x^2+p_y^2}{2(m_1 +m_2)} + \frac{(p_\alpha + p_\gamma)^2}{2(J_1 + m_1 a^2)} + \frac{p_\gamma^2}{2(J_2 + m_2(b^2-l_2^2))}.
\]

Similar computations as in Section \ref{sec:bireal} yield a birealisation for $se^*(2) \times so^*(2)$, which is the Poisson structure of interest in the present context. Following again Remark \ref{rk:abelian}, $p_\alpha$ and $p_\gamma$ are constant parameters and our Hamiltonian Poisson integrators computes the quantities $(p_x, p_y)$. Dynamics on the Lie group $G$ is then recovered in two steps:
\begin{enumerate}
    \item Use the Legendre transform \eqref{eq:p_x}-\eqref{eq:p_gamma} to pass from the momenta $(p_x, p_y, p_\alpha, p_\gamma) \in se^*(2) \times so^*(2)$ to the velocities $(\dot x, \dot y, \dot \alpha, \dot \gamma) \in se(2) \times so(2)$.
    \item Use one of the schemes of the section \ref{sec:Lie_methods} to pass from velocities to positions $(x, y, \alpha, \gamma) \in SE(2) \times SO(2)$ on the Lie group. In the sequel, to obtain positions from our Hamiltonian Poisson integrator, we use the geometric Euler method \eqref{eq:geo_Euler}.
\end{enumerate}

If $p^n = (p_x^n, p_y^n) \in \R{2}$, $p_\alpha \in \R{}$ and $p_\gamma \in \R{}$, we obtain the first-order explicit numerical method $p_n \mapsto p_{n+1}$ given by
\begin{equation}\label{eq:iterates}
    p_{n+1} = (I+ \frac{\bar B}{2})^2 \cdot (I- \frac{\bar B}{2})^{-2} \cdot p_n
\end{equation}
with $\bar B = \frac{\Delta t(\bar p_\alpha + \bar p_\gamma)}{J_1 + m_1 a^2}\begin{pmatrix}
    0 & -1\\
    1 & 0
\end{pmatrix}$ and $(\bar p_\alpha, \bar p_\gamma)$ defined as solutions of
\begin{align}\label{eq:palpha}
    p_\alpha &= \bar p_\alpha \Bigl(1 + \frac{(\Delta t)^2}{4}\left(\frac{\bar p_\alpha + \bar p_\gamma}{J_1 + m_1 a^2}\right)^2\Bigr)\\
    p_\gamma &= \bar p_\gamma \Bigl(1 + \frac{(\Delta t)^2}{4}\left(\frac{\bar p_\gamma}{J_2 + m_2(b^2- l_2^2)}+ \frac{\bar p_\gamma + \bar p_\alpha}{J_1 + m_1 a^2}\right)^2\Bigr)
    \label{eq:pbeta}
\end{align}
$\bar p_\alpha$ and $\bar p_\gamma$ depend on $p_\alpha$ and $p_\gamma$. In the context of free motion, they are computed once and for all at the beginning of the simulation. In the present context of a piecewise constant control, they are computed at every beginning of a new time interval.

\begin{remark}
Note that in the equation \eqref{eq:iterates}, $\| p_{n+1} \| = \| p_n \|$. This is a consequence of the general fact that on a Poisson manifold, Hamiltonian Poisson integrators preserve symplectic leaves of the Poisson structure. In the present case, the symplectic leaves are given by the coadjoint orbits of $se^*(2)$. For a reference on invariant theory of Hamiltonian dynamics on Poisson manifolds, see \cite{Marle1987}.
\end{remark}

\section{Numerical simulations}\label{sec: Numerical simulations}

As announced before, in this section we compare the numerical solutions of the systems \eqref{eq:kinematics} and \eqref{eq:g-kinematics} for various appropriate discretizations. 
The methods split in three groups: standard approaches to differential equations (Euler, Runge-Kutta), group-valued dynamics and Poisson structure based methods, which we have described in the previous section.

\subsection{Choice of data}

We consider the following control: 
\[
\begin{split}
V(t) =& -1,\\
\omega(t) =& A\cos\left(Bt \right) - \sin\left(C\sin\left(Dt \right)\right),
\end{split}
\]
which corresponds to reverse steering with some perturbations.
The key feature of this control is that, in real-life situations, the truck--trailer system may experience reverse jackknifing—a phenomenon where the trailer folds sharply against the truck instead of moving backwards, forming thus an acute angle that compromises maneuverability and stability.
This is an easily identifiable qualitative behaviour that allows us to spot the computational artefacts almost immediately. 
To achieve these results, we chose $A=\frac{\pi}{20}$, $B=\frac{1}{10}$, $C=\frac{\pi}{2}$, and $D=\frac{1}{10}$.

Moreover, the initial system is rather simple. For constant control it admits analytic solutions:
\[
\begin{split}
x(t) =& \frac{V}{\omega} \sin{(\omega t + \alpha_0)},\\
y(t) =& -\frac{V}{\omega} \cos{(\omega t + \alpha_0)},\\
\alpha(t) =& \omega t + \alpha_0.
\end{split}
\]
Regarding the trailer, for a simpler treatment, let us consider the dynamics given by \eqref{eq:kinematics gamma}.
The decision to consider $\gamma$ instead of $\beta$ is justified by the fact that, in this way, the dynamics does not depend on $\alpha$, making it possibile to split between truck and trailer dynamics.
The explicit solution for $\gamma$ depends on the ratio between angular and linear velocities:
\begin{itemize}
    \item if $\omega = \frac{V}{\ell_2}$
\[
\gamma(t) = 2 \arctan{\left( \omega t + C \right)} - \frac{\pi}{2},
\]
\item if $\omega > \frac{V}{\ell_2}$
\[
\gamma(t) = 2 \arctan{ 
%\frac{
 \left(
\frac{V}{\omega \ell_2} + \frac{1}{\omega}\sqrt{\omega^2 - \frac{V^2}{\ell_2^2} \tan{\left( \frac{\sqrt{\omega^2 - \frac{V^2}{\ell_2^2}}}{2} t + C \right)}}
\right),
%}{\omega} 
}
\]
\item if $\omega < \frac{V}{\ell_2}$
\[
\gamma(t) = 
2 \arctan{
\left(
\frac{V}{\omega \ell_2}
+
\frac{\sqrt{\frac{V^2}{\ell_2^2} - \omega^2}}{\omega}
\frac{1 + C e^{-\sqrt{\frac{V^2}{\ell_2^2}-\omega^2}t}}{1 - C e^{-\sqrt{\frac{V^2}{\ell_2^2}-\omega^2}t}}
\right).
}
\]
\end{itemize}
We use these solutions, approximating the control above by piecewise constant functions, and compare it with the other results. 

We perform the simulations for initial conditions
$$
 x(0) = 0, % \,\mathrm{m},
 \quad y(0) = 0,
 %\,\mathrm{m},
 \quad \alpha(0) = 0, 
 %\,\mathrm{rad},
 \quad \gamma(0) = 0. 
 %\,\mathrm{rad}
$$ 
Integration steps are chosen to be $h = 0.5$, $h = 0.1$, and $h = 0.05$, the control approximation is done with on time intervals of length $4 h$. 
The total time horizons are: $T_{fin} = 40$ for $h=0.5$, $h=0.1$, and $T_{fin} = 60$ for $h=0.05$.

\subsection{Results and comparison}

The benchmarking results in comparison to the reference solution (obtained by RK4 with a much finer timestep), are presented in Table \ref{tab:my_label}, and the illustrations are below. The crucial feature that we consider to evaluate the quality of the simulation is the jackknifing phenomenon described above: for the reference trajectory it is absent, meaning that if it happened in simulation the trajectory has definitely deviated from the correct one. Quantitatively this is measured by the relative angle $\gamma$ passing some threshold. 

\begin{figure}[htp] 
\begin{center}
\begin{subfigure}{0.8\textwidth}
\includegraphics[trim={0 0 0 0}, width=\columnwidth]{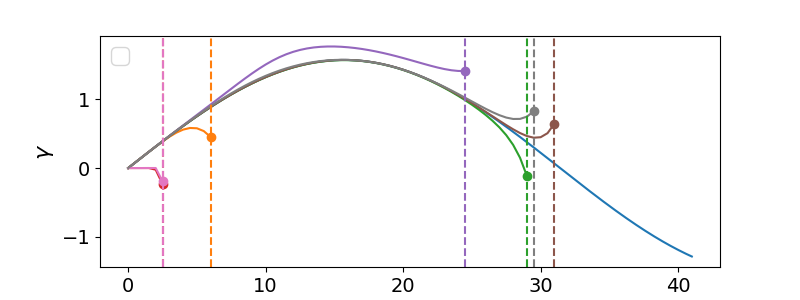}
    \caption{$h=0.5$.}
    \label{img: trajectories}
\end{subfigure}
\hfill
\begin{subfigure}{0.8\textwidth}
\includegraphics[trim={0 0 0 0}, width=\columnwidth]{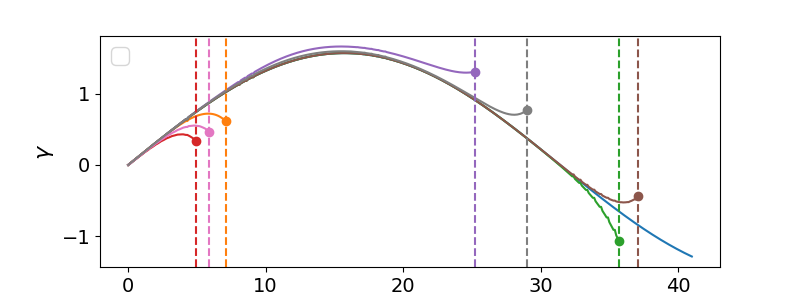}
    \caption{$h=0.1$.}
    \label{img: trajectories}
\end{subfigure}
\hfill
\begin{subfigure}{0.8\textwidth}
\includegraphics[trim={0 0 0 0}, width=\columnwidth]{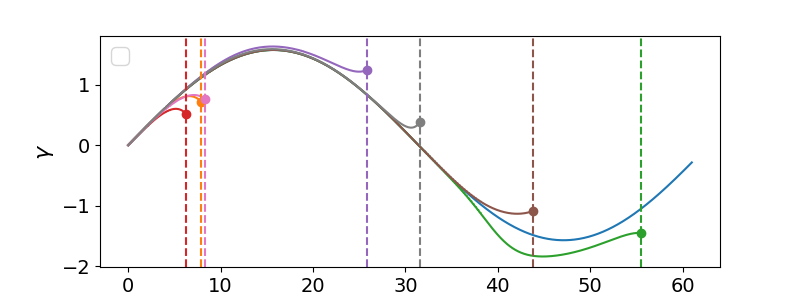}
    \caption{$h=0.05$.}
    \label{img: trajectories gamma}
\end{subfigure}
\caption{Truncated trajectories of $\gamma$ for $h = 0.5$, $h = 0.1$, and $h = 0.05$.   \label{fig:gamma}}
\end{center}
\end{figure}

The Table \ref{tab:my_label} represents the time for which the discretization ``survived'' and the total CPU time of computation. The Figure \ref{fig:gamma} illustrates this deviation process for $\gamma$. For completeness, the full dynamics for other variables is presented in the Appendix \ref{sec:full}.

\begin{table}[h!] 
    \centering
    \begin{tabular}{|c|c|c|c|c|c|c|}
        \hline
        & \multicolumn{2}{c|}{$h=0.5$} & 
                \multicolumn{2}{c|}{$h=0.1$} & 
                \multicolumn{2}{c|}{$h=0.05$} \\
        \cline{2-7}
        Method  & \multicolumn{2}{c|}{$T_{fin}=40$} & 
                \multicolumn{2}{c|}{$T_{fin}=40$} & 
                \multicolumn{2}{c|}{$T_{fin}=60$} \\
        \cline{2-7}
        & Comp & Break & Comp & Break & Comp & Break \\
        \hline
        explicit Euler & 0.009 & 6.0 & 0.03 & 7.1 & 0.04 & 7.9 \\
        \hline
        RK4 continuous commands & 0.022 & 29 & 0.108 & 36 & 0.156 & 41 \\
        \hline
        RK4 discrete commands & 0.026 & 2 & 0.157 & 5 & 0.197 & 41 \\
        \hline
        explicit geometric Euler & 0.012 & 24 & 0.056 & 25 & 0.094 & 26 \\
        \hline
        geometric RK4 & 0.057 & 31 & 0.274 & 37 & 0.438 & 41 \\
        \hline
        exact constant commands & 0.003 & 2 & 0.024 & 6 & 0.026 & 8 \\
        \hline
        Poisson & 0.046 & 30 & 0.209 & 29 & 0.255 & 32 \\
        \hline
    \end{tabular}
    \caption{Machine computation time (Comp) evaluated on the whole time horizon and break time reached when $\gamma > \pi/8$ of the numerical methods.}
    \label{tab:my_label}
\end{table}

% FIGURE GAMMA

One remarks that the geometric (group valued) methods guarantee better precision of the computation of the trajectory, in comparison to standard methods -- this, obviously at the expense of higher computational costs. 
In turn, the Poisson structure based method produces results comparable to geometric ones. 
For the piece-wise control approximation, as expected, there is some equilibrium between the discretization parameter and the quality of solution, which clearly is computed much faster than with conventional methods.

\begin{figure}[htp]
     \centering
     \begin{subfigure}[b]{0.32\textwidth}
         \centering
         \includegraphics[width=\textwidth]{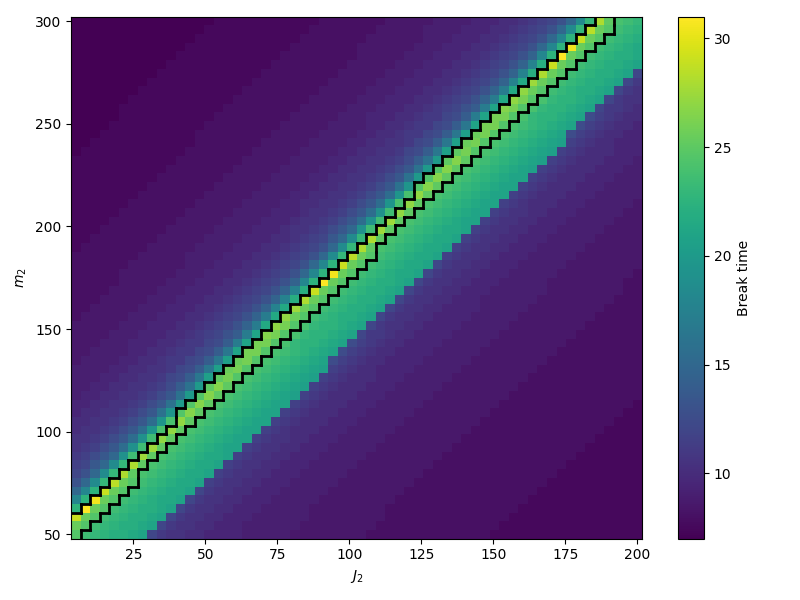}
         \caption{$h = 0.5$}
         \label{fig:y equals x}
     \end{subfigure}
     \hfill
     \begin{subfigure}[b]{0.32\textwidth}
         \centering
         \includegraphics[width=\textwidth]{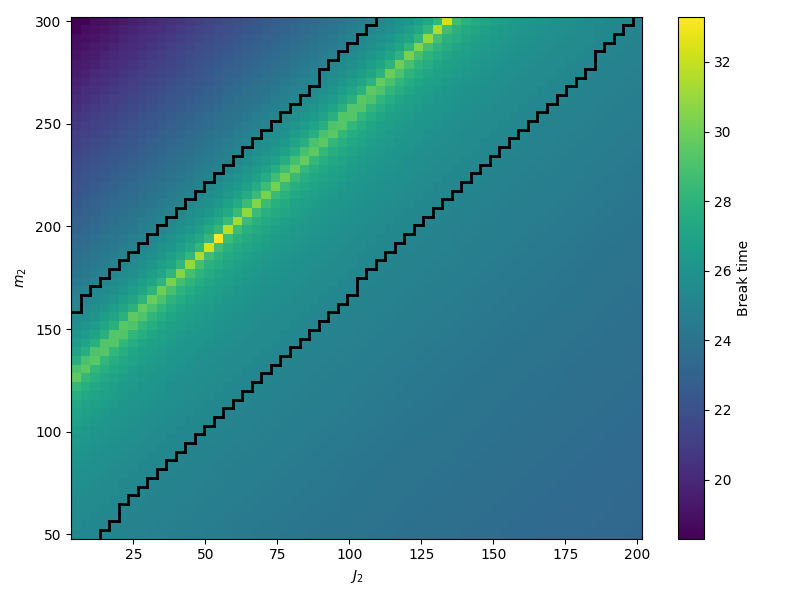}
         \caption{$h = 0.1$}
         \label{fig:three sin x}
     \end{subfigure}
     \hfill
     \begin{subfigure}[b]{0.32\textwidth}
         \centering
         \includegraphics[width=\textwidth]{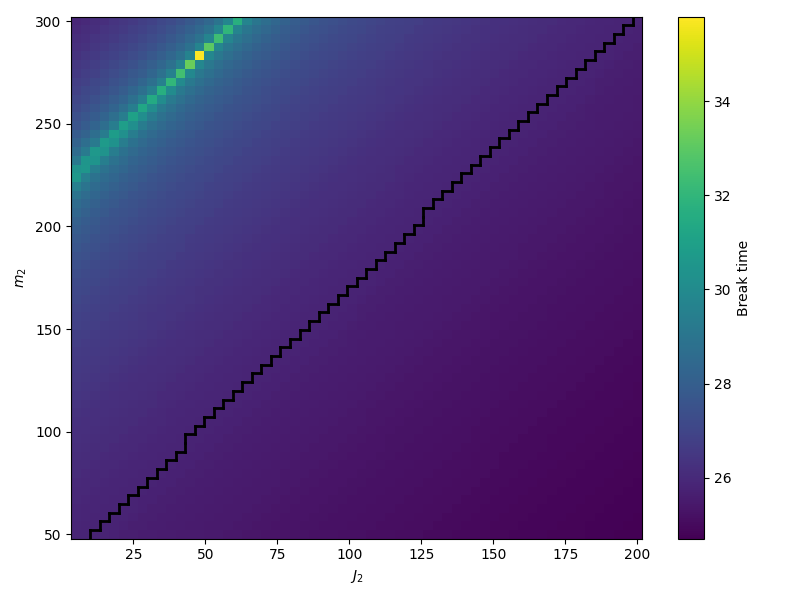}
         \caption{$h = 0.05$}
         \label{fig:five over x}
     \end{subfigure}
        \caption{Break time for Poisson integrator as a function of $m_2$ and $J_2$. In black, the line separating the values for which the Poisson integrator performs better than the geometric Euler integrator.}
        \label{fig:three graphs}
\end{figure}

There is a couple of important points about Poisson structure based methods, that deserve clarification. 
Let us stress again that their construction is very different in the essence from the Lie group inspired ones. First, and attentive reader may have noticed in the appendix that the trajectories for $x_2$ and $y_2$ exhibit some discrepancy for Poisson integrators. But this discrepancy is not a real issue of the method because it comes from post-processing of the actual geometric integration -- those coordinates are computed by usual methods after having applied the method described in \ref{sec:bireal}. And this post-processing turns out to be sensitive to little errors accumulated with the ``phase shift'' produced by the Poisson integrator. 
Second, more importantly, the Poisson-based methods are slightly sensitive to the parameters of the system -- the ones used in the Lagrangian and hence in the Legendre transform, while the group geometric methods are not since they deal essentially with kinematics. We have performed a comparison of Poisson-based and group-based geometric integrators for various values of masses and moments of inertia of the trailer -- those results are illustrated on Figure \ref{fig:three graphs}.

\vspace*{-1em}

\section*{Perspectives}\label{sec: Perspectives}
The ``take home message'' from this series of tests is rather clear and expected: preserving the internal geometry of the initial system is fruitful even for a modified / perturbed one. This fact actually opens a way to two natural sequels of this work. 
The first one is a straighforward generalization of the simple low dimensional system to true-to-life polyarticulated manipulators -- i.e. several interconnected (rigid) links in three-dimensional space. 
Derivation of the equations of motion may be done in the spirit of \cite{noureddine}, and then their internal structure -- copies of the groups $SE(3)$ and $SO(3)$ -- would be used for efficient discretization (\cite{CRS2}). Second, there is also room for improvement of the group-based geometric methods: we are analyzing the classical Lie group -- Lie algebra correspondence results to make them constructive and use them for design of corresponding numerical methods. 
\newpage 

\appendix

\section{Full dynamics} \label{sec:full}
% FIGURE FOR h = 0.5
\begin{figure}[h!]
\begin{subfigure}{\textwidth}
\includegraphics[trim={0 0 0 0}, width=\columnwidth]{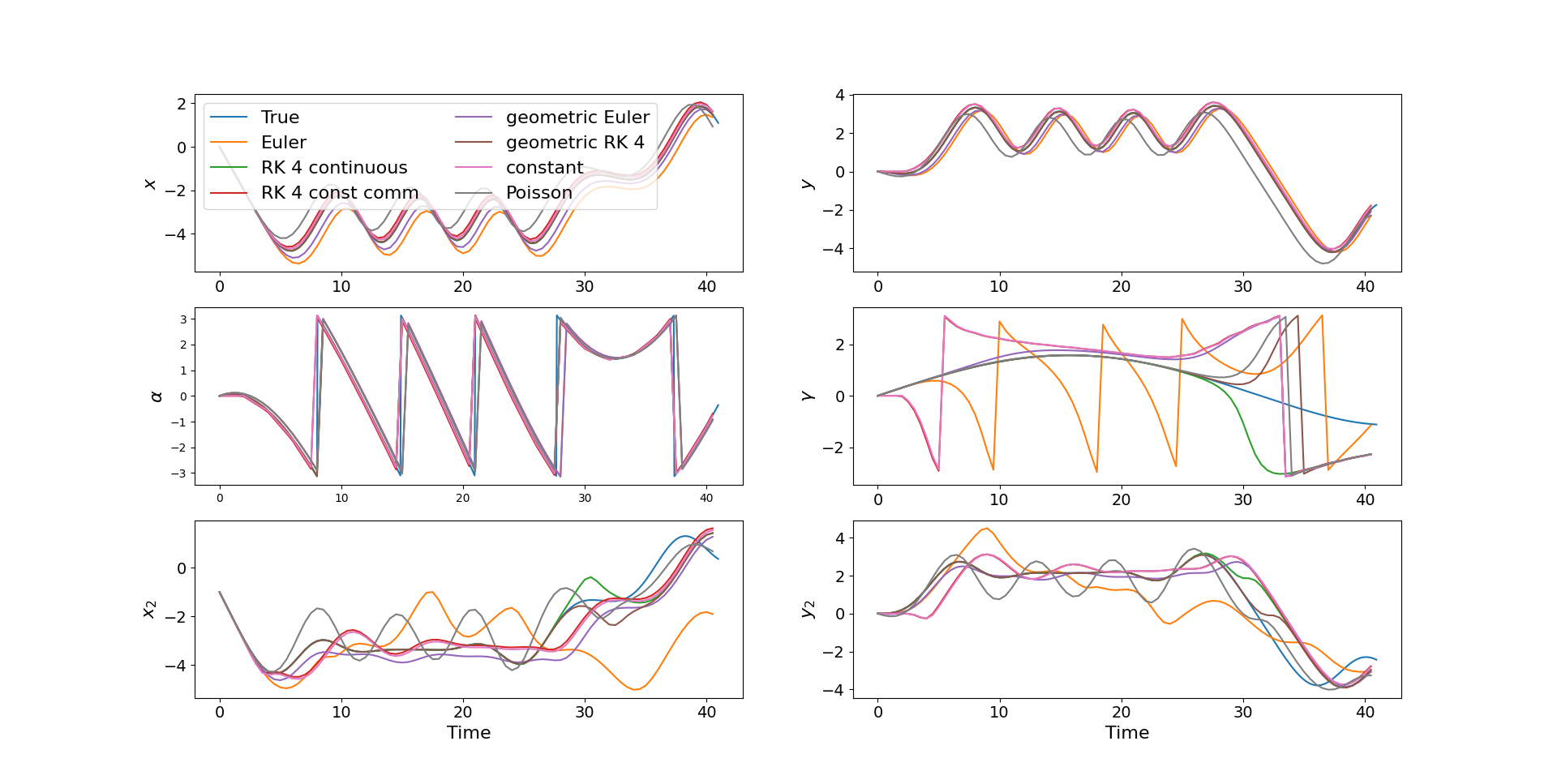}
    \caption{Complete trajectories.}
    \label{img: trajectories}
\end{subfigure}
\hfill
\begin{subfigure}{\textwidth}
\includegraphics[trim={0 0 0 0}, width=\columnwidth]{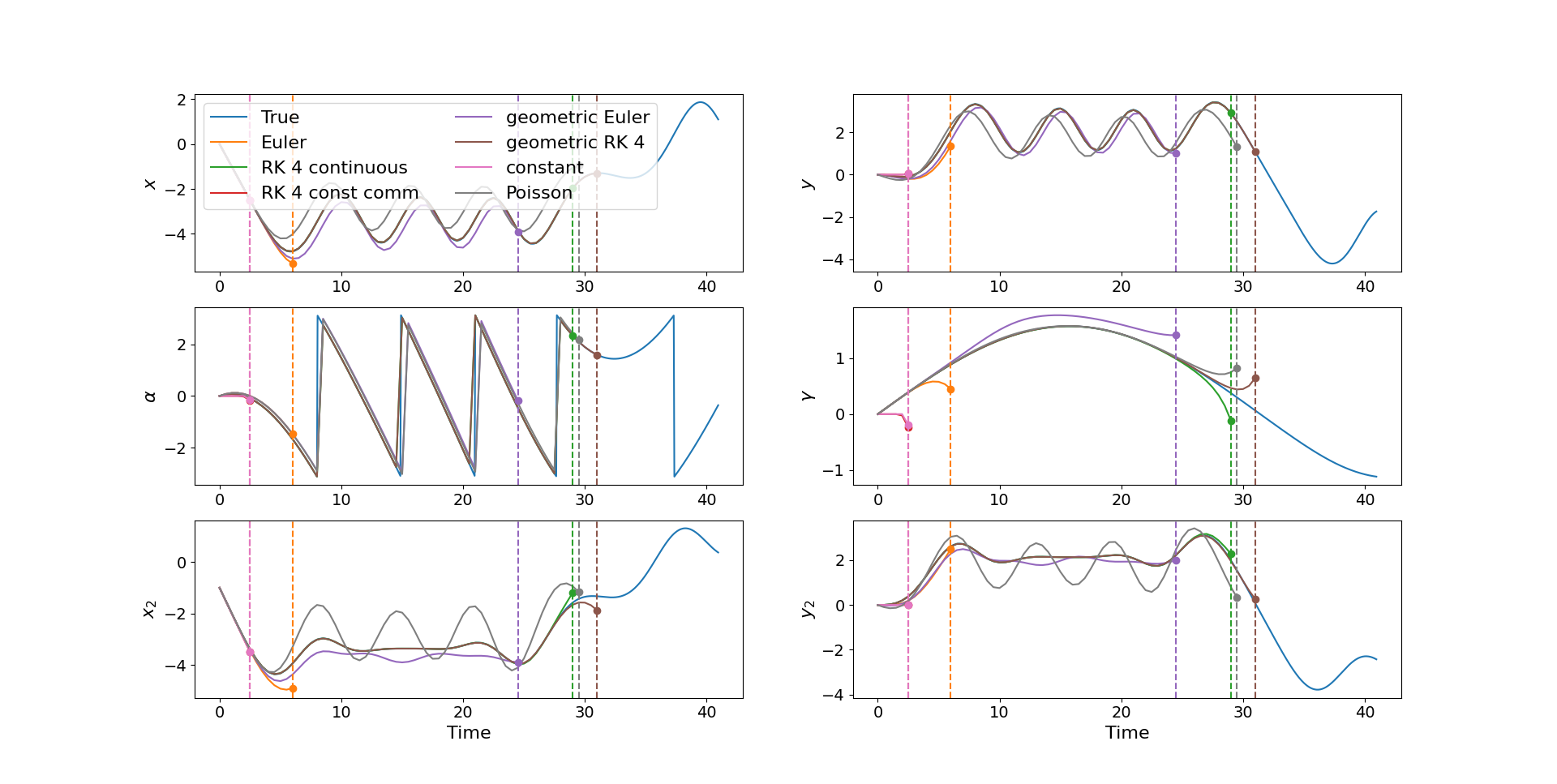}
    \caption{Truncated trajectories.}
    \label{img: trajectories}
\end{subfigure}
\caption{Complete and truncated trajectories of $x$, $y$, $\alpha$, $\gamma$, $x_2$, $y_2$, for $h = 0.5$ and $m_2 = 175.0$, $J_2 = 92.75$.
%\DR{The behavior of $\alpha$ is suspect}
}
\end{figure}
\clearpage

% FIGURE FOR h = 0.1
\begin{figure}[h!]
\begin{subfigure}{\textwidth}
\includegraphics[trim={0 0 0 0}, width=\columnwidth]{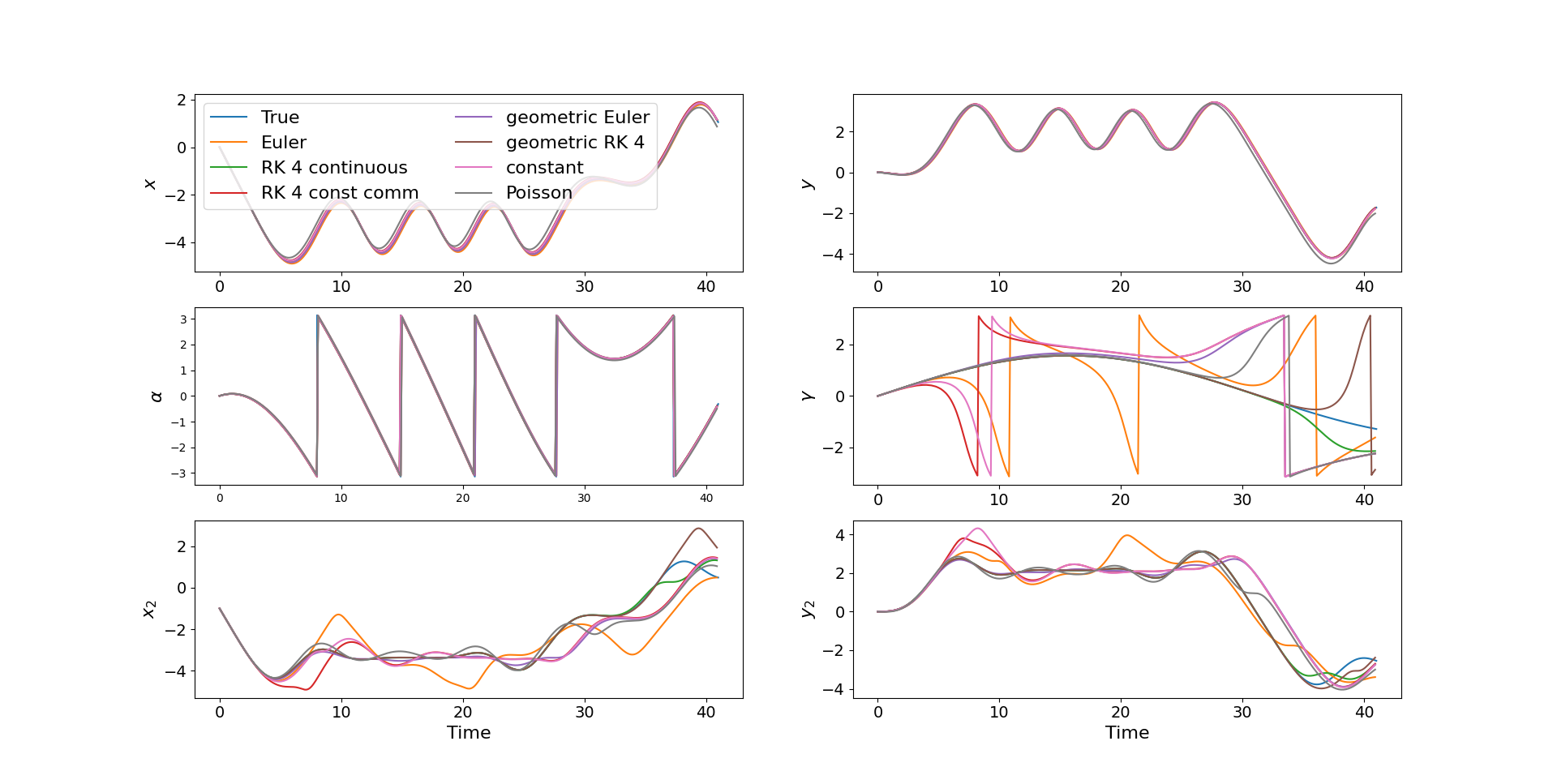}
    \caption{Complete trajectories.}
    \label{img: trajectories}
\end{subfigure}
\hfill
\begin{subfigure}{\textwidth}
\includegraphics[trim={0 0 0 0}, width=\columnwidth]{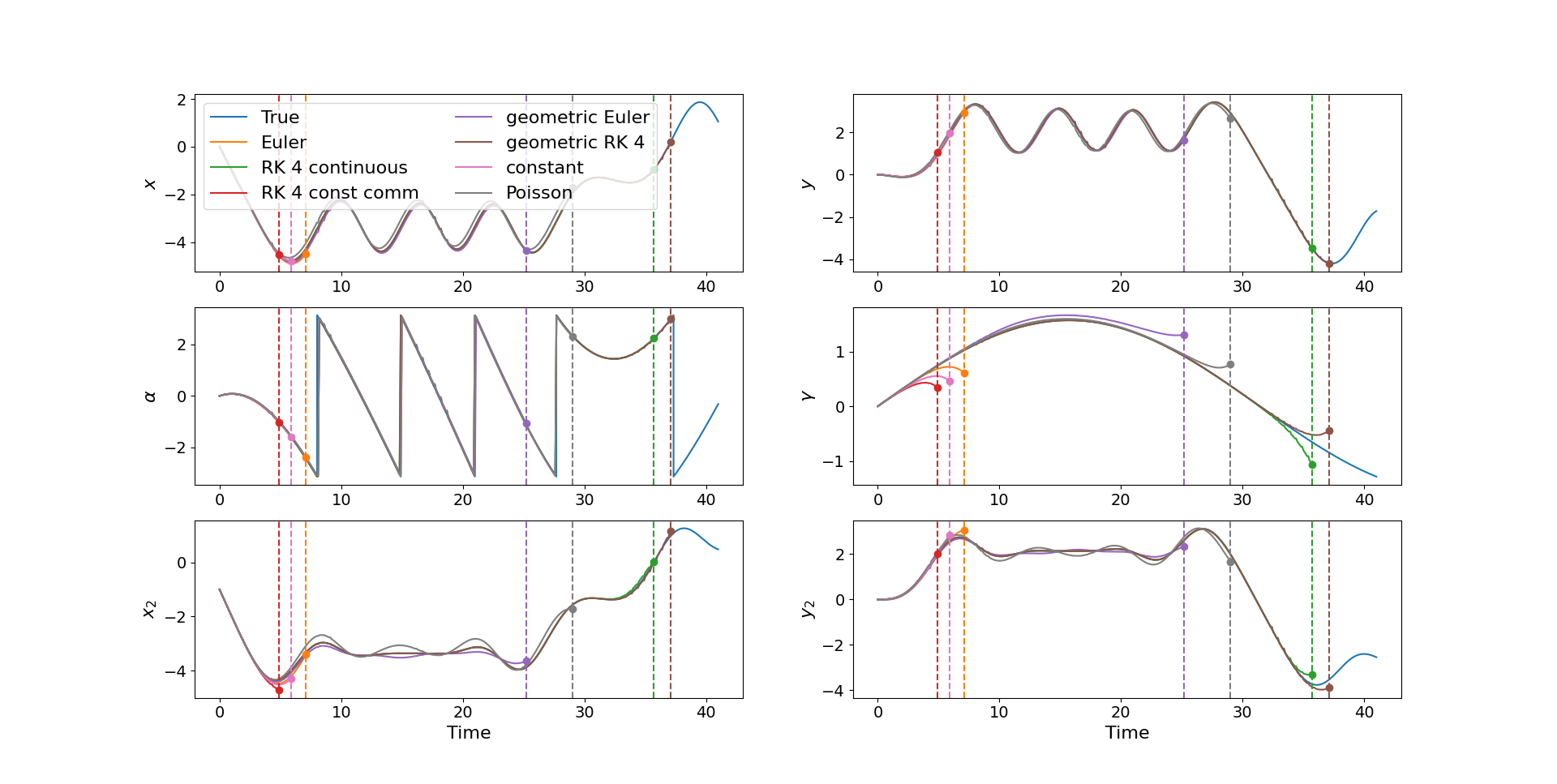}
    \caption{Truncated trajectories.}
    \label{img: trajectories}
\end{subfigure}
\caption{Complete and truncated trajectories of $x$, $y$, $\alpha$, $\gamma$, $x_2$, $y_2$, for $h = 0.1$ and $m_2 = 125.0$, $J_2 = 5.0$.}
\end{figure}
\clearpage

% FIGURE FOR h = 0.05
\begin{figure}[h!]
\begin{subfigure}{\textwidth}
\includegraphics[trim={0 0 0 0}, width=\columnwidth]{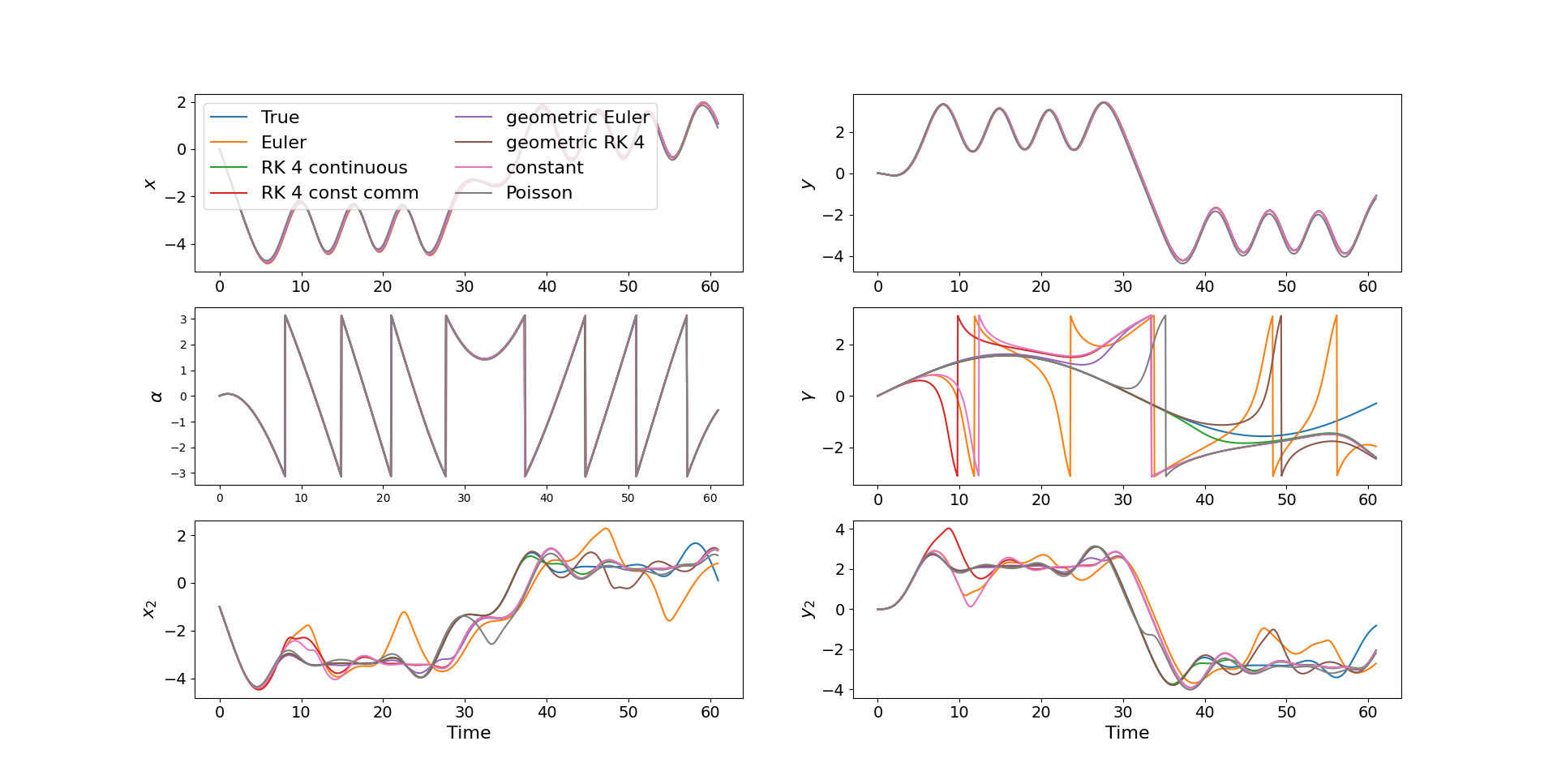}
    \caption{Complete trajectories.}
    \label{img: trajectories}
\end{subfigure}
\hfill
\begin{subfigure}{\textwidth}
\includegraphics[trim={0 0 0 0}, width=\columnwidth]{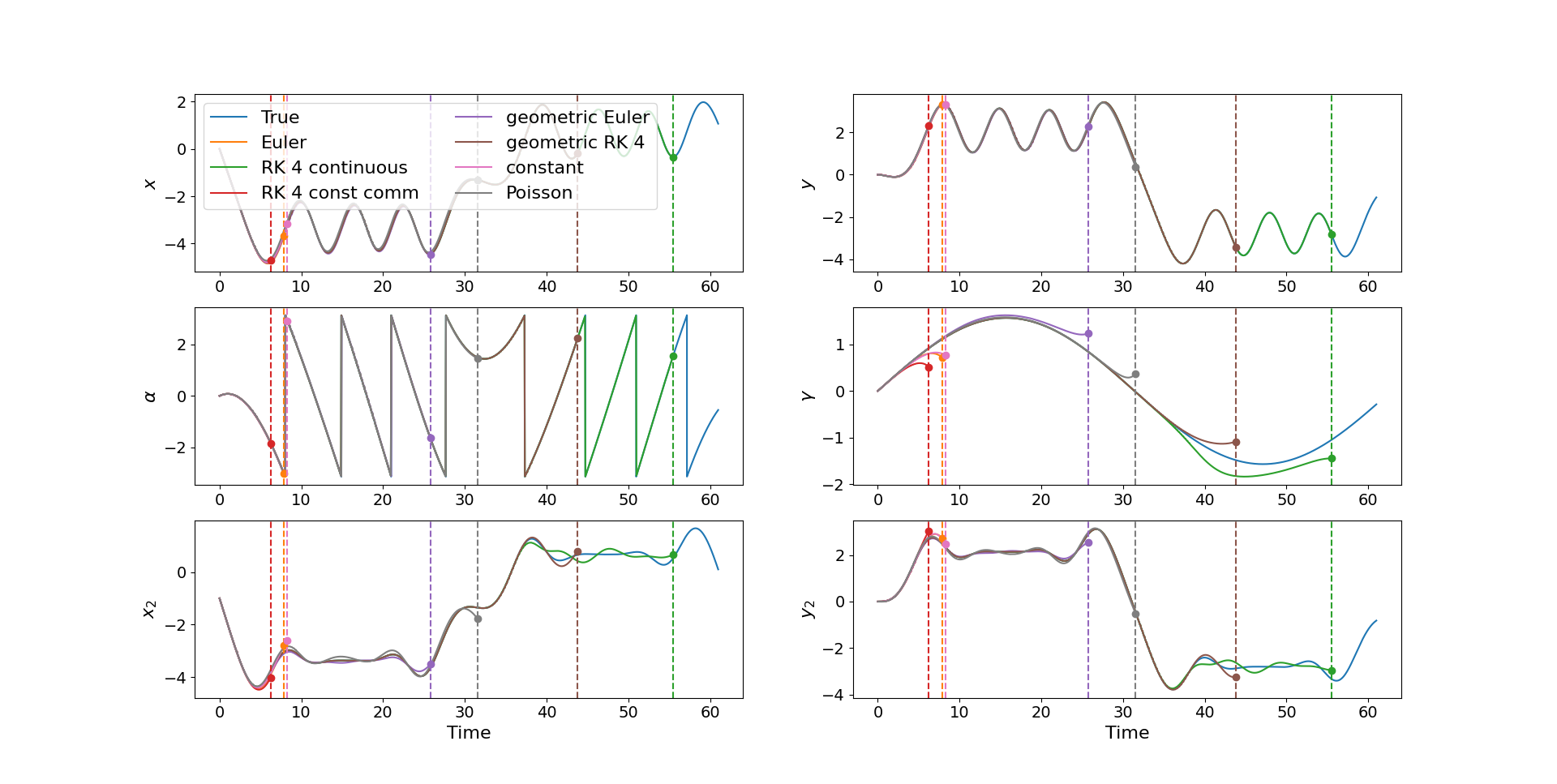}
    \caption{Truncated trajectories.}
    \label{img: trajectories}
\end{subfigure}
\caption{Complete and truncated trajectories of $x$, $y$, $\alpha$, $\gamma$, $x_2$, $y_2$, for $h = 0.05$ and $m_2 = 225.0$, $J_2 = 5.0$.}
\end{figure}

\clearpage

\bibliographystyle{abbrv}
\bibliography{bib}

@article{CRS2,
author = {Cosserat, O. and Rigo, D. and Salnikov, V.},
title = {Structure preserving numerical methods for large poly-articulated systems},
journal = {in preparation},
year= {2026}
}

@article{noureddine,
title = {Kane's formalism and {L}ie group theory},
journal = {Mechanics Research Communications},
volume = {25},
number = {4},
pages = {385-393},
year = {1998},
issn = {0093-6413},
doi = {https://doi.org/10.1016/S0093-6413(98)00051-2},
url = {https://www.sciencedirect.com/science/article/pii/S0093641398000512},
author = {Aziz Hamdouni and Noureddine Taibi}
}

@article{dirac1,
author = {Salnikov, V. and Hamdouni, A.},
title = {From modelling of systems with constraints to generalized geometry and back to numerics},
journal = {Z Angew Math Mech.},
volume = {99, 6},
year= {2019}
}

@article{LSH,
author = {Loziienko, D. and Salnikov, V. and Hamdouni, A.},
title = {Construction of Pseudo-Geometric Integrators},
year = {2022},
issue_date = {Apr 2022},
publisher = {Plenum Press},
address = {USA},
volume = {48},
number = {2},
issn = {0361-7688},
url = {https://doi.org/10.1134/S0361768822020074},
doi = {10.1134/S0361768822020074},
journal = {Program. Comput. Softw.},
month = apr,
pages = {102–106},
numpages = {5}
}

@article{PHS1,
author = {Salnikov, V. and Falaize, A. and Loziienko, D.},
title = {Learning port-Hamiltonian systems -- algorithms},
journal = {Computational Mathematics and Mathematical Physics},
year= {2023}
}

@article{PHS2,
author = {Salnikov, V.},
title = {Port-Hamiltonian systems: structure recognition and applications},
journal = {Programming and Computer Software},
volume = {50, 2},
year= {2024}
}

@article{isola-ber-car,
author = {Bersani, A.M. and Caressa, P. and dell'Isola, F.},
title = {Approximation of dissipative systems by elastic chains: Numerical evidence},
journal = {Mathematics and Mechanics of solids},
volume = {28, 2},
year= {2023}
}

@article{OC-VS-dissip,
author = {Chekeres, O. and Salnikov, V. and D'Annibale, F.},
title = {{From approximation of dissipative systems to representative space-time volume elements for metamaterials}},
journal = {Continuum Mech. Thermodyn.},
volume = {36},
pages = {1597-1605},
year= {2024}

}

@article{SaCSa,
author = {Salnikova Chekeres, Olga and Salnikov, Vladimir},
title ={Supergeometry and dissipative quantum fields for engineers},
journal = {Mathematics and Mechanics of Solids},
volume = {0},
number = {0},
pages = {10812865261479640},
year = {2026},
doi = {10.1177/10812865261479640},
URL = {https://doi.org/10.1177/10812865261479640},
}

@article{marsden1,
title = {{Dirac structures in Lagrangian mechanics Part I: Implicit Lagrangian systems}},
journal = {Journal of Geometry and Physics},
volume = {57},
number = {1},
pages = {133-156},
year = {2006},
issn = {0393-0440},
doi = {https://doi.org/10.1016/j.geomphys.2006.02.009},
url = {https://www.sciencedirect.com/science/article/pii/S0393044006000192},
author = {Hiroaki Yoshimura and Jerrold E. Marsden},
}

@article{marsden2,
title = {{Dirac structures in Lagrangian mechanics Part II: Variational structures}},
journal = {Journal of Geometry and Physics},
volume = {57},
number = {1},
pages = {209-250},
year = {2006},
issn = {0393-0440},
doi = {https://doi.org/10.1016/j.geomphys.2006.02.012},
url = {https://www.sciencedirect.com/science/article/pii/S0393044006000246},
author = {Hiroaki Yoshimura and Jerrold E. Marsden},
}

@article{verlet,
  title = {Computer "Experiments" on Classical Fluids. I. Thermodynamical Properties of Lennard-Jones Molecules},
  author = {Verlet, Loup},
  journal = {Phys. Rev.},
  volume = {159},
  issue = {1},
  pages = {98--103},
  numpages = {0},
  year = {1967},
  month = {Jul},
  publisher = {American Physical Society},
  doi = {10.1103/PhysRev.159.98},
  url = {https://link.aps.org/doi/10.1103/PhysRev.159.98}
}

@article{yoshida,
title = {Construction of higher order symplectic integrators},
journal = {Physics Letters A},
volume = {150},
number = {5},
pages = {262-268},
year = {1990},
issn = {0375-9601},
doi = {https://doi.org/10.1016/0375-9601(90)90092-3},
url = {https://www.sciencedirect.com/science/article/pii/0375960190900923},
author = {Haruo Yoshida},
}

@article{oscar,
	author = {Cosserat, O.},
	journal = {Journal of Geometry and Physics},
	title = {{Symplectic groupoids for {P}oisson integrators}},
	url = {https://arxiv.org/abs/2205.04838},
	year = {2023}}

@article{CHR,
	author = {Razafindralandy, D. and Hamdouni, A. and Chhay, M.},
	doi = {10.1186/s40323-018-0110-y},
	journal = {{Advanced Modeling and Simulation in Engineering Sciences}},
	month = Dec,
	number = {1},
	pages = {16},
	publisher = {{SpringerOpen}},
	title = {{A review of some geometric integrators}},
	volume = {5},
	year = {2018}}

@article{RSHD,
	author = {Razafindralandy, D. and Salnikov, V. and Hamdouni, A. and Deeb, A.},
	doi = {10.1186/s40323-019-0130-2},
	journal = {Adv. Model. and Simul. in Eng. Sci.},
	number = {5},
	title = {Some robust integrators for large time dynamics},
	url = {https://doi.org/10.1186/s40323-019-0130-2},
	volume = {6},
	year = {2019}}

@article{Oscar2022,
	author = {Cosserat, O. and Laurent-Gengoux, C. and Salnikov, V.},
	journal = {Mathematics and Mechanics of Solids},
	title = {Numerical methods in {P}oisson geometry and their application to mechanics},
	url = {https://arxiv.org/abs/2303.15883},
	year = {2024},
	DOI = {doi:10.1177/10812865231217096}}

@book{Hairer2006,
	author = {Hairer, E. and Lubich, C. and Wanner, G.},
	publisher = {Springer Series in Computational Mathematics},
	title = {Geometric Numerical Integration},
	year = {2002}}

@book{Marle1987,
	author = {Libermann, P. and Marle, C.-M.},
	publisher = {Kluwer Academic Publishers},
	title = {Symplectic Geometry and Analytical Mechanics},
	year = {1987}}

@article{dirac2023,
	author = {Cosserat, O. and Kotov, A. and Laurent-Gengoux, C. and Ryvkin, L. and Salnikov, V.},
	journal = {to appear in Mathematics and Mechanics of Complex Systems},
	title = {On {D}irac structures admitting a variational approach},
	year = {2023}}

@article{daria2021,
	author = {Loziienko, D. and Hamdouni, A. and Salnikov, S.},
	journal = {Mathematics and Mechanics of Complex Systems},
	title = {Generalized and graded geometry for mechanics : a comprehensive introduction},
	year = {2021}}

@article{cosserat2025,
      title={Some stability properties of Hamiltonian {P}oisson integrators}, 
      author={Oscar Cosserat},
      year={2025},
      eprint={2511.14303},
      journal = {arXiv:2511.14303},
      archivePrefix={arXiv},
      url={https://arxiv.org/abs/2511.14303}, 
}

@article{Busnot2025,
  author    = {Adrien Busnot Laurent and Oscar Cosserat},
  title     = {{B}utcher series for Hamiltonian {P}oisson integrators through symplectic groupoids},
  journal   = {arXiv: 2503.05000, to appear in Annali di Matematica Pura ed Applicata},
  eprint    = {2503.05000},
  year      = {2025},
  url       = {https://arxiv.org/abs/2503.05000},
  archivePrefix = {arXiv},
  primaryClass = {math.NA}
}

@article{munthe1995lie,
  title={Lie-{B}utcher theory for {R}unge-{K}utta methods},
  author={Munthe-Kaas, Hans},
  journal={BIT Numerical Mathematics},
  volume={35},
  number={4},
  pages={572--587},
  year={1995},
  publisher={Springer}
}

@article{munthe1998runge,
  title={{R}unge-{K}utta methods on {L}ie groups},
  author={Munthe-Kaas, Hans},
  journal={BIT Numerical Mathematics},
  volume={38},
  number={1},
  pages={92--111},
  year={1998},
  publisher={Springer}
}

@article{munthe1999high,
  title={High order {R}unge-{K}utta methods on manifolds},
  author={Munthe-Kaas, Hans},
  journal={Applied Numerical Mathematics},
  volume={29},
  number={1},
  pages={115--127},
  year={1999},
  publisher={Elsevier}
}

@article{bloch2004nonholonomic,
  title={Nonholonomic mechanics and control},
  author={Bloch, Anthony M and Brogliato, B},
  journal={Appl. Mech. Rev.},
  volume={57},
  number={1},
  pages={B3--B3},
  year={2004}
}

@inproceedings{rigo2024state,
  title={State estimation for a tractor semi-trailer system using a minimum-energy filter},
  author={Rigo, Damiano and Saccon, Alessandro and Alirezaei, Mohsen and Lefeber, Erjen and Sansonetto, Nicola and Muradore, Riccardo},
  booktitle={2024 European Control Conference (ECC)},
  pages={1--6},
  year={2024},
  organization={IEEE}
}

@article{colombo2026discrete,
  title={Discrete-time generalized canonical transformations for non-autonomous systems},
  author={Colombo, Leonardo and de Diego, David Martin and Muradore, Riccardo and Rigo, Damiano and Sansonetto, Nicola},
  journal={arXiv preprint arXiv:2607.12914},
  year={2026}
}

@article{rigo2024geometric,
  title={Geometric optimal filtering for an articulated n-trailer vehicle with unknown parameters},
  author={Rigo, Damiano and Sansonetto, Nicola and Muradore, Riccardo},
  journal={International Journal of Robust and Nonlinear Control},
  volume={34},
  number={18},
  pages={11868--11886},
  year={2024},
  publisher={Wiley Online Library}
}

@article{rigo2023second,
  title={Second-order-optimal filtering on $\mathfrak{se}(2) \times \mathbb{R}^2$ for the {C}haplygin sleigh},
  author={Rigo, Damiano and Sansonetto, Nicola and Muradore, Riccardo},
  journal={Systems \& Control Letters},
  volume={178},
  pages={105568},
  year={2023},
  publisher={Elsevier}
}

@article{rigo2022second,
  title={Second-order-optimal filter on {L}ie groups for planar rigid bodies},
  author={Rigo, Damiano and Segala, Chiara and Sansonetto, Nicola and Muradore, Riccardo},
  journal={IEEE Transactions on Automatic Control},
  volume={67},
  number={9},
  pages={4971--4977},
  year={2022},
  publisher={IEEE}
}

@inproceedings{rigo2021comparison,
  title={A comparison between the extended Kalman filter and a minimum-energy filter in the {TSE}(2) case},
  author={Rigo, Damiano and Sansonetto, Nicola and Muradore, Riccardo},
  booktitle={2021 60th IEEE Conference on Decision and Control (CDC)},
  pages={6175--6180},
  year={2021},
  organization={IEEE}
}

\end{document}